\documentclass[10pt]{article}

\usepackage{amssymb,amsthm,amsmath}
\usepackage{enumerate}
\usepackage{graphicx,color}
\usepackage{setspace}
\usepackage[hidelinks]{hyperref}

\newcommand{\dd}{\mathrm{d}}

\newcommand{\1}{\textbf{1}}
\newcommand{\R}{\mathbb{R}}

\newcommand{\cH}{\mathcal{H}}

\newcommand{\scal}[2]{\left\langle #1, #2 \right\rangle}

\DeclareMathOperator{\vol}{vol}
\DeclareMathOperator{\dvg}{div}

\newtheorem{theorem}{Theorem}
\newtheorem{lemma}[theorem]{Lemma}

\theoremstyle{remark}

\theoremstyle{definition}

\title{\vspace{-3em}Cube slicing from within}
\author{Colin Tang and Tomasz Tkocz$^\dagger$\footnote{Email: ttkocz@math.cmu.edu. 
Research supported in part by 
Simons Foundation International, Travel Support for Mathematicians grant SFI-MPS-TSM-00025936.}
}

\date{\begin{normalsize}
\emph{$^\dagger$Department of Mathematical Sciences, Carnegie Mellon University, Pittsburgh, PA 15213, USA} 
\end{normalsize}}

\begin{document}

\maketitle

\begin{abstract}
We present an intrinsically geometric proof of Ball's cube slicing inequality, adapting a recent simple proof discovered in a probabilistic framework. 
\end{abstract}

\bigskip

\begin{footnotesize}
\noindent {\em 2020 Mathematics Subject Classification.} Primary 52A40; Secondary 60E15, 26D15.

\noindent {\em Key words.} Ball's cube slicing, cube, volume of sections, Schur-convexity, uniform distribution, flux identity
\end{footnotesize}

\bigskip

\section{Introduction}

What is the maximal-volume hyperplane section of the unit-volume cube 
\[
Q_n = [-\textstyle{\frac12}, \textstyle{\frac12}]^n
\] 
in $\R^n$? It is a simple consequence of the Brunn-Minkowski inequality that translating a section to the centre of the cube cannot decrease its volume. 
One might instinctively guess that a maximal-volume central cut is given by the slice perpendicular to a main diagonal. 
Ball's cube slicing inequality of \cite{Ball-cube} is a delightful result asserting somewhat surprisingly that that is not the case, with maximal-volume cuts attained at the slice $Q_n \cap (1, 1, 0, \dots, 0)^\perp$ (the latter has volume $\sqrt2$, whilst the diagonal cut is of volume asymptotic to $\sqrt{6/\pi}$, as $n \to \infty$, as follows from the local central limit theorem). 

As elementary and fundamental as this seems, there has not been an elementary, purely geometric proof, to our knowledge. This note fills in the gap, supplying a new ``intrinsic'' approach, presented entirely within the geometric framework of the cube itself, hopefully making Ball's result more accessible, since it requires nothing beyond advanced calculus (the divergence theorem). We build on the recent work \cite{TT}, where a new probabilistic approach has been developed, completely bypassing the original Fourier analytic route (which nevertheless has been extremely influential and powerful). We refer for instance to \cite{TT}, or the survey \cite{NT-surv}, for a historical account, further references, as well as broader context and motivations (rooted in geometry of numbers).

To set up convenient notation, we let
\[ 
Q_n = I^n = [-\textstyle{\frac12}, \textstyle{\frac12}]^n, \qquad I = [-\textstyle{\frac12}, \textstyle{\frac12}], 
 \]
be the unit-volume symmetric cube $Q_n$ in $\R^n$, the Cartesian product of the unit length symmetric interval $I$ and introduce the volume function of the central section
\begin{equation}\label{eq:A-def}
A(a) = \vol_{n-1}(Q_n \cap a^\perp), \qquad a \in S^{n-1}
 \end{equation}
by the hyperplane $a^\perp = \{x \in \R^n, \ \scal{x}{a} = 0\}$ with its normal vector $a$, normalised to be of unit length so that $A$ is defined on the unit sphere $S^{n-1}$ in $\R^n$. As usual, $\scal{\cdot}{\cdot}$ is the standard inner product and $|\cdot|$ its induced Euclidean norm. 

This note is devoted to a geometric proof of Ball's theorem.

\begin{theorem}[Ball, \cite{Ball-cube}]\label{thm:Ball}
For every unit vector $a$ in $\R^n$, $n \geq 2$, we have
\begin{equation}\label{eq:Ball}
A(a) \leq \sqrt{2}.
\end{equation}
This is sharp, with equality attained if and only if $a = (\frac{1}{\sqrt{2}}, \frac{1}{\sqrt{2}}, 0, \dots, 0)$, up to coordinate reflections and permutations.
\end{theorem}

The gist of the argument concerns replacing the section function $A(a)$ by a somewhat better behaved one,
\begin{equation}\label{eq:S-def}
S(a) = \int_{Q_n} |{\scal{x}{a}}| \, \dd x, \qquad a \in S^{n-1}.
 \end{equation}
We mention in passing that this is a natural object in convex geometry, particularly geometric tomography: $S(a)$ is the support function of the so-called centroid body $\Gamma Q_n$ of $Q_n$; geometrically, $2S(a)$ is the length of the projection of $\Gamma Q_n$ onto $a\R$. We refer for instance to \cite{Gardner}. 


The said replacement of $A(a)$ by $S(a)$ is achieved by means of a sharp global \emph{bridge} inequality $A(a) \leq 6S(a)$ (Ingredient 1), and the gain is that $S(a)$ enjoys better monotonicity properties than $A(a)$, namely Schur-convexity in the squared coordinates (Ingredient 2). Combining these two ingredients will lead to a full proof of \eqref{eq:Ball}. 
There is a common mechanism explaining both, which involves the moments of inertia of the central slice.

We develop these steps in the next three sections and then tie them up to a full proof of \eqref{eq:Ball}.

\section{Analysis on the slice}

For the unit vector $a$, we denote the central slice by $K_a$,
\[ 
K_a = Q_n \cap a^\perp.
 \]
Recall that $A(a)$ denotes the volume of the slice.
Its \emph{normalised} moments of inertia will appear rather naturally in the ensuing calculations; we denote them by $J_j(a)$,
\[ 
J_j(a) = \frac{1}{A(a)}\int_{K_a} x_j^2 \, \dd\cH(x), \qquad j = 1, \dots, n,
 \]
where the integration is with respect to Euclidean volume on the slice, the $(n-1)$-dimensional Hausdorff measure on $a^\perp$. It is convenient to introduce the barycentre $\mu(a)$ of the half-cube,
\[
Q_+(a) = Q_n \cap \{x \in \R^n, \ \scal{x}{a} \geq 0\},
\]
(whose volume is $\frac12$),
that is
\[ 
\mu(a) = \left[\begin{smallmatrix}
\mu_1(a) \\ \vdots \\ \mu_n(a)
\end{smallmatrix}\right], \qquad \mu_j(a) = 2\int_{Q_+(a)} x_j \, \dd x.
 \]
We remark that, thanks to symmetry,
\begin{equation}\label{eq:S-mu}
S(a) = \int_{Q_n} |{\scal{a}{x}}| \, \dd x = 2 \int_{Q_+(a)} \scal{a}{x} \dd x = \scal{a}{2\int_{Q_+(a)} x \, \dd x} = \scal{a}{\mu(a)}.
 \end{equation}
All of these quantities are connected by a simple flux identity. This uses the fact that the boundary of the half-cube $Q_+(a)$ consists of the slice $K_a$ and the relevant portions of the original cube facets.

\begin{lemma}[Flux identity]\label{lm:flux}
For every unit vector $a$ in $\R^n$ and every $k = 1, \dots, n$, we have
\begin{equation}\label{eq:flux-k}
\mu_k(a) = a_kA(a)\left(\frac14 - J_k(a)\right).
\end{equation}
As a result,
\begin{equation}\label{eq:flux}
S(a) = A(a)\sum_{j=1}^n a_j^2\left(\frac14 - J_j(a)\right) = A(a)\left(\frac14 - \sum_{j=1}^n a_j^2J_j(a)\right).
\end{equation}
\end{lemma}
\begin{proof}
We fix an index $1 \leq k \leq n$ and define the vector field
\[ 
F(x) = \left(\frac14 - x_k^2\right)e_k = \left[\begin{smallmatrix} 0 \\ \vdots \\ 0 \\ \frac14 - x_k^2 \\ 0 \\ \vdots \\ 0 \end{smallmatrix}\right].
 \]
Plainly,
\[ 
\dvg F(x) = -2x_k.
 \]
The divergence theorem applied to $F$ over $Q_+(a)$ thus gives
\begin{align*}
-\mu_k(a) = \int_{Q_+(a)} (-2x_k) \, \dd x &= \int_{Q_+(a)} \dvg F(x) \, \dd x \\
&= \int_{\partial Q_+(a)} \scal{F(x)}{\nu(x)} \dd\cH(x),
 \end{align*}
where $\nu(x)$ denotes the outer unit normal vector on the integration surface.
Note that on the two parallel facets of the cube perpendicular to $e_k$, $F$ vanishes (since $x_k = \pm\frac12$ therein), whilst $F$ is tangent to the remaining facets, implying $\scal{F(x)}{\nu(x)} = 0$ therein. Consequently, the flux contribution comes only from the slice portion $K_a$ of the boundary of the half-cube, where the outer normal is $-a$,
\[ 
\int_{\partial Q_+(a)} \scal{F(x)}{\nu(x)} \dd\cH(x) = \int_{K_a} \scal{F(x)}{-a} \dd \cH(x).
 \]
Finally, 
\[ 
\int_{K_a} \scal{F(x)}{-a} \dd \cH(x) 
= -a_k\int_{K_a} \left(\frac14 - x_k^2\right) \dd \cH(x) 
= -a_kA(a)\left(\frac14 - J_k(a)\right),
 \]
which gives \eqref{eq:flux-k}. Multiplying both sides of \eqref{eq:flux-k} by $a_k$ and summing over all indices $k$, in view of \eqref{eq:S-mu}, leads to 
\[ 
S(a) = \scal{a}{\mu(a)} = \sum_{j=1}^n a_j\mu_j(a) = A(a)\sum_{j=1}^n a_j^2\left(\frac14 - J_j(a)\right),
 \]
that is \eqref{eq:flux}.
\end{proof}

The main input comes from the following concentration-type estimates on the moments of inertia.

\begin{lemma}[Concentration]\label{lm:inertia}
Let $a$ be a unit vector in $\R^n$. Then
\begin{enumerate}[(i)]
\item\label{lm:J-bd} 
$J_k(a) \leq \frac{1}{12}$, for every $k \leq n$;
\item\label{lm:J-monot}
$J_k(a) \leq J_\ell(a)$ whenever $|a_k| \geq |a_\ell|$, for any indices $k, \ell \leq n$.
\end{enumerate}
\end{lemma}

\begin{proof}
To work with integrals on the slice $K_a$, it will be convenient to identify it with a lower-dimensional cube intersected with one symmetric slab. To this end, we choose a nonzero coefficient of $a$, say $a_n \neq 0$, and write
\[ 
a = (a', a_n), \qquad a' = (a_1, \dots, a_{n-1}) \in \R^{n-1}.
 \]
The cutting hyperplane $a^\perp = \{x \in \R^n, \scal{x}{a} = 0\}$ is then naturally parametrised by the bijective linear map $T\colon \R^{n-1} \to a^\perp$,
\[ 
T(y) = \left[\begin{smallmatrix}
y \\ -\frac{1}{a_n}\scal{a'}{y}
\end{smallmatrix}\right], \qquad y \in \R^{n-1}.
 \]
Then $K_a = Q_n \cap a^\perp$ is the bijective image of the polytope
\[ 
P_a = \left\{y \in I^{n-1}, \ |{\scal{a'}{y}}| \leq \frac12|a_n|\right\}
 \]
under the map $T$. Since $T$ is linear and bijective onto $a^\perp$, the $(n-1)$-dimensional volume is multiplied by a constant $c_T > 0$. As a result, for every integrable test function $\phi$, the change of variables theorem yields
\[ 
\int_{K_a} \phi(x) \, \dd\cH(x) = c_T\int_{P_a} \phi(Ty) \, \dd y,
 \]
where the last integral is simply over the region (polytope) $P_a$ in $\R^{n-1}$ with respect to the usual Lebesgue measure. In particular, choosing $\phi(x) = 1$ and $\phi(x) = x_j^2$ yields
\[ 
J_j(a) = \frac{1}{A(a)}\int_{K_a} x_j^2 \, \dd\cH(x) = \frac{1}{|P_a|}\begin{cases} \int_{P_a} y_j^2 \, \dd y, & j < n, \\ \int_{P_a} \left(\frac{1}{a_n}{\scal{a'}{y}}\right)^2 \dd y, & j = n.\end{cases}
 \]
(the factor $c_T$ cancels). Note that the selection of the last coordinate for the identification was arbitrary. We proceed with the actual proof.

\emph{Proof of (i):} we fix an index $k \leq n$; in the case when $|a_k| = 1$, we have $J_k(a) = 0$ since on the slice $K_a = Q_n \cap \{x_k = 0\}$, plainly $x_k = 0$. Otherwise, there is a nonzero coefficient of $a$ other than $a_k$, so after permuting coordinates (if needed), we can assume that $k=1$, $a_n \neq 0$. As above,
\[ 
J_1(a) = \frac{1}{|P_a|}\int_{P_a} y_1^2 \, \dd y.
 \]
If $n=2$, then $P_a$ is a symmetric interval in $\R$ and the assertion is clear. We can therefore assume from now on that $n \geq 3$.
Define the section function of $P_a$,
\[ 
w(t) = \frac{1}{|P_a|}\vol_{n-2}\left\{ z \in I^{n-2}, \ (t,z) \in P_a \right\}, \qquad t \in \R.
 \]
This function is in fact supported on $I = [-\frac12, \frac12]$, and is plainly even. Fubini's theorem gives that it is normalised to be a probability density,
\[ 
\int_I w(t) \, \dd t = 1,
 \]
and its second moment (variance) is the relevant moment of inertia,
\[ 
J_1(a) = \int_{I} t^2w(t) \, \dd t.
 \]
The argument closes with the following two claims.

\textbf{Claim 1.} The function $w$ is even on $\R$ and nonincreasing on $[0, +\infty)$.

\textbf{Claim 2.} For every even probability density function $f$ on $I$, nonincreasing on $[0, \frac12]$, we have 
\[
\int_I t^2f(t) \, \dd t \leq \frac{1}{12}.
\]

Claim 1 follows at once from the Brunn--Minkowski inequality, but here we give an elementary proof using the cube structure. We have,
\[ 
|P_a|w(t)=\1_I(t)W(a_1t)
 \]
with
\[ 
W(t) = \int_{\R}\dots\int_{\R}\left[ \prod_{j=2}^{n-1}\1_{[-\frac12,\frac12]}(y_j)\1_{[-\frac{|a_n|}{2},\frac{|a_n|}{2}]}\left(t + \sum_{j=2}^{n-1} a_jy_j\right) \right]\dd y_2 \dots \dd y_{n-1},
 \]
which is plainly even. It remains to argue that $W$ is nonincreasing on the positive half-line. If $a_2 = \dots = a_{n-1} = 0$, then $W$ is simply the indicator of $[-|a_n|/2, |a_n|/2]$. Otherwise,  integrating out the components where $a_j = 0$ and changing variables for the remaining ones, we see that $W$ is of the form
\[ 
W(s) = \text{const}\cdot\int_{\R}\dots\int_{\R} \left[\prod_j\1_{[-\alpha_j,\alpha_j]}(z_j)\1_{[-\alpha, \alpha]}\left(s-\sum_j z_j\right)\right] \dd z,
 \]
where $\alpha=|a_n|/2$, $\alpha_j=|a_j|/2$, and the product and integrals run over the nonzero coefficients among $a_2,\dots,a_{n-1}$.
This represents $W$ as the convolution of the indicators of symmetric intervals; we justify inductively that such convolutions possess the desired property: for an even function $g$ decreasing away from zero,
\[ 
\frac{\dd }{\dd s}\int_{s-h}^{s+h} g(u) \,\dd u = g(s+h)-g(s-h) \leq 0, \qquad s > 0,
 \]
for almost every $s > 0$, because $|s+h| \geq |s-h|$. This proves Claim 1.

Claim 2 can be seen by using a layer-cake decomposition,
\[ 
\int_I t^2f(t) \, \dd t = \int_I t^2\left(\int_{0 < s < f(t)} \dd s\right) \dd t = \int_0^\infty \left(\int_{t: f(t) > s}t^2 \, \dd t\right) \dd s.
 \]
Up to endpoints, each nonempty superlevel set $\{t: f(t) > s\}$ is a symmetric interval, say $[-r, r]$ and on each such interval, using $r \leq \frac12$,
\[ 
\int_{-r}^r t^2 \, \dd t = \frac{2r^3}{3} = \frac{r^2}{3}\int_{-r}^r \dd t \leq \frac{1}{12}\int_{-r}^r \dd t. \]
Plugging this back and reversing the layer-cake decomposition yields the claim. Alternatively, we can invoke the integral form of Chebyshev's inequality for the (oppositely) monotone functions $t^2$ and $f(t)$ on $[0,\frac12]$ and then use symmetry,
\[ 
\int_I t^2f(t) \, \dd t \leq \int_I t^2\,\dd t \int_I f(t) \,\dd t = \frac{1}{12}.
 \] 

\emph{Proof of (ii):} we fix two distinct indices $k, \ell$ with $|a_k| \geq |a_\ell|$; in the degenerate case, when all the other components of $a$ vanish, we necessarily have $a_k \neq 0$; the slice $K_a$ is given by $\{x \in Q_n, \ a_kx_k + a_\ell x_\ell = 0\}$, thus, pointwise on $K_a$,
\[ 
x_k^2 = \frac{a_\ell^2}{a_k^2}x_\ell^2 \leq x_\ell^2,
 \]
which, integrated, immediately gives
\[ 
J_k(a) \leq J_\ell(a).
 \]
Otherwise, we can select a nonzero component of $a$ outside the $k$th and $\ell$th coordinates. Using the symmetries of the cube, after coordinate permutations and reflections, we can then assume that
\[ 
k=1,\ \ell=2,\qquad a_1 \geq a_2 \geq 0, \qquad a_n \neq 0,
 \]
and the polytope $P_a$ becomes
\[ 
P_a = \left\{(y_1, y_2, z) \in I \times I \times I^{n-3}, \ |{a_1y_1+a_2y_2 + \scal{b}{z}}| \leq \frac{|a_n|}{2}\right\},
 \]
where $b$ is the vector $a$ with $a_1, a_2, a_n$ removed. We have
\[ 
J_i(a) = \frac{1}{|P_a|}\int_{P_a} y_i^2 \, \dd y, \qquad i = 1, 2.
 \]
Now it is natural to introduce the fibre-volume function: for $n \geq 4$ we let
\[ 
w(t) = \vol_{n-3}\left\{z \in I^{n-3}, \ |{t + \scal{b}{z}}|\leq \frac{|a_n|}{2}\right\},
 \]
and when $n=3$, we put $w(t) = \1_{[-|a_n|/2, |a_n|/2]}(t)$ (consistent with the usual zero-dimensional volume convention).
Using Fubini's theorem, we can write
\[ 
J_2(a) - J_1(a) = \frac{1}{|P_a|}\int_{I^2} (y_2^2 - y_1^2) w(a_1y_1 + a_2y_2) \, \dd y_1 \,\dd y_2, 
 \]
where $|P_a|$ is the (full) $(n-1)$-dimensional volume of the polytope $P_a$.
Interchanging $y_1$ and $y_2$ and averaging leads to
\[ 
2|P_a|\Big(J_2(a) - J_1(a)\Big) = \int_{I^2} (y_2^2-y_1^2)\Big[ w(a_1y_1 + a_2y_2) - w(a_1y_2+a_2y_1)\Big] \dd y_1 \, \dd y_2.
 \]
Crucially,
\[ 
(a_1y_1 + a_2y_2)^2 - (a_1y_2+a_2y_1)^2 = (a_1^2-a_2^2)(y_1^2-y_2^2).
 \]
By the same centred-interval averaging argument as in Claim 1, the function $w$ is even and nonincreasing on the positive half-line. Thus the integrand is nonnegative, provided that $|a_1|\geq|a_2|$. Hence $J_1(a)\leq J_2(a)$.
\end{proof}

\section[Ingredient 1: Moving from sections to the centroid body]{Ingredient 1: Moving from sections to the centroid body via the bridge $A \leq 6S$}

\begin{lemma}[Bridge]\label{lm:bridge}
For every unit vector $a$ in $\R^n$, we have
\[ 
A(a) \leq 6S(a).
 \]
\end{lemma}
\begin{proof}
Applying  the bounds of Lemma \ref{lm:inertia} \eqref{lm:J-bd} in the flux identity \eqref{eq:flux}, that is $J_j(a) \leq \frac{1}{12}$, we get
\[ 
S(a) = A(a)\sum_{j=1}^{n} a_j^2\left(\frac{1}{4} - J_j(a)\right) \geq \left(\frac{1}{4} - \frac{1}{12}\right)A(a) = \frac{1}{6}A(a).\qedhere
 \]
\end{proof}

\section{Ingredient 2: Schur-convexity for the centroid body}

We use classical notions of majorisation; see, e.g., \cite{HLP, MOA} for background. The following lemma is the first-moment case of the theorem of Lata\l a and Oleszkiewicz
from \cite{LO-uniform}. For an alternative proof based on intersections of densities, see \cite[Section~3]{ENT-moments}.

\begin{lemma}[Schur-convexity]\label{lm:Schur}
The function 
\[
F(t) = S(\sqrt{t_1}, \dots, \sqrt{t_n})
\] 
is Schur-convex on the simplex $\{t \in \R_+^n, \ \sum t_j = 1\}$.
\end{lemma}
\begin{proof}
It is convenient to use the Schur-Ostrowski criterion. To take the derivatives, note that the functions $S$ and $F$ extend naturally to all of $\R^n$ and $\R_+^n$, respectively. We have, for $t_k > 0$,
\begin{align*}
\frac{\partial F(t)}{\partial t_k} = \frac{\partial}{\partial t_k} \int_{Q_n} \left|\sum_j \sqrt{t_j}x_j\right| \dd x &= \frac{1}{2\sqrt{t_k}}\int_{Q_n} x_k \operatorname{sgn}\left(\sum_j \sqrt{t_j}x_j\right) \dd x \\
&= \frac{1}{2\sqrt{t_k}}2\int_{x \in Q_n: \ \sum \sqrt{t_j}x_j \geq 0} x_k \, \dd x
 \end{align*}
(the differentiation under the integral is justified by dominated convergence; for fixed $t_k > 0$, the relevant difference quotients of the integrand defining $F$ are bounded by $\frac{|x_k|}{\sqrt{t_k}}$; they converge pointwise outside the hyperplane $\sum_j \sqrt{t_j}x_j = 0$, which is of volume $0$).
Letting $a = (\sqrt{t_1}, \dots, \sqrt{t_n})$, using that $F$ is homogeneous, we can assume that $a$ is a unit vector, and then recognise the last integral as related to the barycentre, $\mu_k(a) = 2\int_{Q_+(a)}x_k \, \dd x$. Therefore, with the flux identity \eqref{eq:flux-k}, we obtain
\[ 
\frac{\partial F(t)}{\partial t_k} - \frac{\partial F(t)}{\partial t_\ell} = \frac{\mu_k(a)}{2a_k} - \frac{\mu_\ell(a)}{2a_\ell} = \frac{A(a)}{2}\Big(J_\ell(a) - J_k(a)\Big).
 \]
Now Lemma \ref{lm:inertia} \eqref{lm:J-monot} justifies the desired Schur-convexity via the Schur-Ostrowski criterion: $(t_k-t_\ell)\left(\frac{\partial F}{\partial t_k} - \frac{\partial F}{\partial t_\ell}\right) \geq 0$ (the function $F$ is plainly symmetric under coordinate permutations). Finally, the continuity of $F$ extends the majorisation comparison to the boundary of the simplex.
\end{proof}

\section[Proof of Ball's cube slicing inequality]{Proof of Ball's cube slicing \eqref{eq:Ball}}

Thanks to the symmetries of the cube, it suffices to consider the case $a_1 \geq \dots \geq a_n \geq 0$. A neat geometric argument from Ball's original paper dispenses with the case when one of the coordinates $a_j$ is large, since
\[ 
A(a) \leq \frac{1}{a_j},
 \]
for every $j$ with $a_j > 0$. Indeed, the projection of $K_a \subset a^\perp$  onto $e_j^\perp$ is contained in the unit $(n-1)$-dimensional cube and thus has volume at most $1$. On the other hand, its volume equals the volume of $K_a$ multiplied by the cosine of the angle between the normal vectors $a$ and $e_j$, that is $\scal{a}{e_j} = a_j$, thus
\[ 
a_jA(a) = a_j|K_a| = |\text{Proj}_{e_j^\perp}(K_a)| \leq 1.
 \]
Consequently, \eqref{eq:Ball} follows when $a_1 \geq \frac{1}{\sqrt2}$. 

Suppose now that $a_1 < \frac{1}{\sqrt2}$. Equipped with Schur-convexity, we use the very basics of majorisation. Crucially, the squared coefficients are majorised by the \emph{spikiest} probability vector with all coordinates at most $\frac{1}{2}$, 
\[
(a_1^2, \dots, a_n^2) \prec (\tfrac12, \tfrac12, 0, \dots, 0).
\]
Let
\[ 
a_\star \ = \ \left(\frac{1}{\sqrt2}, \frac{1}{\sqrt2}, 0, \dots, 0\right).
 \]
Therefore,
\[ 
S(a) \leq S(a_\star) = \int_{I^2} \left|\frac{x_1+x_2}{\sqrt{2}}\right| \dd x_1 \dd x_2 = \frac{1}{3\sqrt{2}},
 \]
by Lemma \ref{lm:Schur}. Using the bridge, Lemma \ref{lm:bridge},
\[ 
A(a) \leq 6S(a) \leq \frac{6}{3\sqrt{2}} = \sqrt{2}.
 \]
This finishes the proof of the inequality. To see that it is attained, the section at $a_\star$ is the product of a segment of length
$\sqrt2$ and a unit $(n-2)$-cube, so of volume $\sqrt{2}$.

Finally, we exclude other equality cases. If $a_1>1/\sqrt2$, the projection bound is strict. Suppose that $a_1\leq1/\sqrt2$ and $a\neq a_\star$. Then
\[
 \delta=\min\left\{\frac14,\sum_{j\geq3}a_j^2\right\}>0.
\]
Set
\[
 b(t)=\left(\frac1{\sqrt2},\sqrt{\frac12-t},\sqrt t,
 0,\ldots,0\right),\qquad 0\leq t\leq\delta.
\]
The squared coordinates of $a$ are majorised by those of $b(\delta)$, so $S(a)\leq S(b(\delta))$ by Lemma~\ref{lm:Schur}. Since $\delta > 0$, it remains to show that $S(b(t))$ is strictly decreasing, because then
\[
A(a)\leq6S(a) \leq 6S(b(\delta)) <6S(a_\star)=\sqrt2.
\]

For $0<t<\delta$, the derivative identity from the proof of Lemma~\ref{lm:Schur} yields
\[
\frac{\dd}{\dd t}S(b(t)) =\frac{A(b(t))}{2}\bigl(J_2(b(t))-J_3(b(t))\bigr).
\]
As in the proof of Lemma~\ref{lm:inertia}, eliminating $x_1$ parametrises the slice by $P\times I^{n-3}$; the constant volume factor cancels in the normalised moments. Symmetrising gives
\[
 2|P|\bigl(J_3(b(t))-J_2(b(t))\bigr)
 =\int_{I^2}(u^2-v^2)
 \bigl[\1_P(v,u)-\1_P(u,v)\bigr]\,\dd u\,\dd v,
\]
with the polytope
\[ 
 P=\left\{(u,v)\in I^2, \ \left|\sqrt{\tfrac12-t} u+\sqrt{t}v\right| \leq \frac1{2\sqrt2}\right\}.
 \]
Fix $0<t<\delta$, scale by $\sqrt2$ and denote $s = 2t$. Note $\sqrt{1-s} > \sqrt{s}$. Reproducing the key calculation, we recall that the integrand is nonnegative, since
\[
\left(\sqrt{1-s}\,u+\sqrt{s}\,v\right)^2 -\left(\sqrt{s}\,u+\sqrt{1-s}\,v\right)^2 =(1-2s)(u^2-v^2).
\]
Indeed, $s = 2t < \frac12$, so $u^2\geq v^2$ implies $\1_P(v,u)\geq\1_P(u,v)$, with both inequalities reversed when $u^2\leq v^2$. For strictness, the two lines
\[
 \sqrt{1-s}\,u+\sqrt{s}\,v=\frac12,
 \qquad
 \sqrt{s}\,u+\sqrt{1-s}\,v=\frac12
\]
are distinct and cross inside the square $(0,1/2)^2$, since $\sqrt{1-s}+\sqrt{s}>1$. Thus the two indicators differ on a set of positive area off the diagonal, where the integrand is strictly positive. Thus $\frac{\dd}{\dd t}S(b(t))<0$ for $0<t<\delta$. By continuity at the endpoints, $S(b(\delta))<S(b(0))=S(a_\star)$, completing the proof.


\begin{thebibliography}{9}

\bibitem{Ball-cube}
Ball, K.,
Cube slicing in $\R^n$.
Proc. Amer. Math. Soc. 97 (1986), no.~3, 465--473.

\bibitem{ENT-moments}
Eskenazis, A., Nayar, P., Tkocz, T.,
Sharp comparison of moments and the log-concave moment problem.
Adv. Math. 334 (2018), 389--416.

\bibitem{Gardner}
Gardner, R. J.,
Geometric tomography.
Second edition, Encyclopedia of Mathematics and its Applications, 58,
Cambridge University Press, Cambridge, 2006.


\bibitem{HLP}
Hardy, G. H., Littlewood, J. E., P\'olya, G.,
Inequalities.
Second edition, Cambridge University Press, Cambridge, 1952.


\bibitem{LO-uniform}
Lata\l a, R., Oleszkiewicz, K.,
A note on sums of independent uniformly distributed random variables.
Colloq. Math. 68 (1995), no.~2, 197--206.

\bibitem{MOA}
Marshall, A. W., Olkin, I., Arnold, B. C.,
Inequalities: Theory of Majorization and Its Applications.
Second edition, Springer Series in Statistics,
Springer, New York, 2011.

\bibitem{NT-surv}
Nayar, P., Tkocz, T.,
Extremal sections and projections of certain convex bodies: a survey.
In: Harmonic analysis and convexity, 343--390,
Adv. Anal. Geom., 9, De Gruyter, Berlin, 2023.

\bibitem{TT}
Tang, C., Tkocz, T.,
Szarek and Ball made simple.
arXiv:2610.28384, 2026.

\end{thebibliography}
\end{document}